\documentclass[12pt, reqno]{amsart}
\usepackage{amsmath, amsthm, amscd, amsfonts, amssymb, graphicx, xcolor, tabularx, booktabs}
\usepackage[mathcal]{euscript}
\usepackage[bookmarksnumbered, colorlinks, plainpages]{hyperref}

\theoremstyle{definition}
\newtheorem{theorem}{Theorem}[section]
\newtheorem{lemma}[theorem]{Lemma}
\newtheorem{proposition}[theorem]{Proposition}

\newtheorem{definition}[theorem]{Definition}

\theoremstyle{remark}

\numberwithin{equation}{section}

\newcommand{\BC}{\mathbb{C}}

\newcommand{\BR}{\mathbb{R}}

\newcommand{\CA}{\mathcal{A}}
\newcommand{\CB}{\mathcal{B}}
\newcommand{\CC}{\mathcal{C}}

\newcommand{\CF}{\mathcal{F}}
\newcommand{\CG}{\mathcal{G}}
\newcommand{\CH}{\mathcal{H}}

\newcommand{\CM}{\mathcal{M}}

\newcommand{\CR}{\mathcal{R}}
\newcommand{\CS}{\mathcal{S}}

\newcommand{\CU}{\mathcal{U}}

\newcommand{\FA}{\mathfrak{A}}

\newcommand{\FO}{\mathfrak{O}}

\newcommand{\FS}{\mathfrak{S}}

\newcommand{\gs}{\geqslant}
\newcommand{\ls}{\leqslant}
\newcommand{\pt}[1]{\left(#1\right)}
\newcommand{\cb}[1]{\left\{#1\right\}}
\newcommand{\abs}[1]{\left|#1\right|}
\newcommand{\jk}[1]{\left\langle#1\right\rangle}
\newcommand{\norm}[1]{\parallel\!\!#1\!\!\parallel}

\newcommand{\sgn}{\mathrm{sgn}}
\newcommand{\fl}[1]{\left\lfloor#1\right\rfloor}

\newcommand{\orb}{\mathrm{orb}}
\newcommand{\supp}{\mathrm{supp}}
\newcommand{\spec}{\mathrm{spec}}
\newcommand{\GL}{\mathrm{GL}}
\newcommand{\Spl}{\mathrm{Spl}}
\newcommand{\sfT}{\mathsf{T}}
\newcommand{\id}{\mathrm{id}}

\begin{document}
\setcounter{page}{1}
\centerline{}
\centerline{}
	
\title[]{\large L\lowercase{inear} E\lowercase{llis}-F\lowercase{riedgut}-P\lowercase{ilpel} T\lowercase{heorem}}

\author[]{\large J\lowercase{iaqi} L\lowercase{iao}$^1$ \lowercase{and} Y\lowercase{uxuan} Y\lowercase{ang}$^2$$^{*}$}
	
\address{$^{1}$ School of Mathematics and Physics, University of Science and Technology Beijing, Beijing 100083, China}
\email{\textcolor[rgb]{0.00,0.00,0.84}{liaojq19@ustb.edu.cn}}
	
\address{$^{2}$ School of Mathematical Sciences, Beijing University of Posts and Telecommunications, Beijing 100876, China}
\email{\textcolor[rgb]{0.00,0.00,0.84}{yangyx@bupt.edu.cn}}

\thanks{$^*$ Corresponding author}

\begin{abstract}
	
We establish a linear analogue of the Ellis-Friedgut-Pilpel theorem for the symmetric group $\mathfrak{S}_n$. Let $\mathcal{S}^{(n - 1, 1)}$ denote its complex standard representation. A family $\mathcal{F} \subseteq \mathfrak{S}_n$ is $r$-wise $t$-intersecting with respect to $\mathfrak{S}_n\curvearrowright\mathcal{S}^{(n - 1, 1)}$ if for every $g_1, \ldots, g_r \in \mathcal{F}$, the subspace $\{v \in \mathcal{S}^{(n - 1, 1)}: g_1v = \cdots = g_rv\}$ has complex dimension at least $t$. For each fixed positive integer $t$ and all sufficiently large $n$, we determine the maximum size of such a family and characterize all families attaining it. We also obtain analogous sharp bounds and equality characterizations for $r$-cross $t$-intersecting families.
		
\end{abstract} \maketitle

\section{Introduction}

\subsection{History}

Intersection problems ask how large a family of mathematical objects can be when every pair of its members satisfies a prescribed condition. A fundamental example is the Erd\H{o}s-Ko-Rado \cite{MR0140419} theorem: if $n \gs 2k$ and $\CF$ is a family of $k$-subsets of $[n] := \cb{1, 2, \ldots, n}$ with $A \cap B \ne \varnothing$ for all $A, B \in \CF$, then $\abs{\CF} \ls \binom{n - 1}{k - 1}$. The bound is attained by all $k$-subsets containing a prescribed element. Requiring $\abs{A\cap B} \gs t$ leads to the theory of $t$-intersecting families, in which the relationship between the parameters and the structure of extremal examples become considerably richer. The survey of Frankl and Tokushige \cite{MR3534067} and Ellis \cite{MR4421401} describe this theory and its extensions to vector spaces, graphs, permutations and group actions.

For permutations, the customary notion of intersection is agreement at points of the underlying set. A family $\CF \subseteq \FS_n$ is $t$-intersecting with respect to $\FS_n\curvearrowright[n]$ if $|\{i \in [n]: g_1(i) = g_2(i)\}| \gs t$ for all $g_1, g_2 \in \CF$. An immediate example is obtained by prescribing the images of $t$ distinct points. Such a family is a coset of a pointwise stabilizer (also known as $t$-coset) and has size $(n - t)!$. Ellis, Friedgut and Pilpel \cite{MR2784326} proved that, for each fixed $t$ and all sufficiently large $n$ depending on $t$, this is the largest possible size, resolving the Deza-Frankl \cite{MR0439648} conjecture. Their proof combines spectral bounds with the representation theory of the symmetric group. In particular, the passage from intersection conditions to independent sets in suitable Cayley graphs makes non-abelian Fourier analysis a natural tool for these problems.

Ellis and Lifshitz \cite{MR4484211} subsequently obtained a stronger conclusion under a weaker hypothesis: for fixed $t$ and sufficiently large $n$, a family in which no two distinct permutations agree at exactly $t - 1$ points also has size at most $(n - t)!$, with equality precisely for $t$-cosets. A central ingredient is the approximation of such families by juntas, expressed as unions of boundedly many families defined by prescribing a bounded number of images. Together, these results illustrate how local agreement restrictions can force both sharp bounds and substantial global structure.

In the present paper, agreement is measured on the complex standard representation $\CS^{(n - 1, 1)} := \cb{(z_1, \ldots, z_n)^{\mathsf{T}} \in \BC^n: \sum_{i = 1}^{n}z_i = 0}$.

\begin{definition}
Let $n, t, r$ be three positive integers with $r \gs 2$. For $r$ subsets $\CF_1, \ldots, \CF_r \subseteq \FS_n$, they are called \emph{$r$-cross $t$-intersecting} (with respect to $\FS_n\curvearrowright\CS^{(n - 1, 1)}$) if $\dim_{\BC}\{v \in \CS^{(n - 1, 1)}: g_1v = \cdots = g_rv\} \gs t$ for any $(g_1, \ldots, g_r) \in \CF_1 \times \cdots \times \CF_r$. In particular, a subset $\CF \subseteq \FS_n$ is called \emph{$r$-wise $t$-intersecting} if $\CF_1 = \cdots = \CF_r = \CF \subseteq \FS_n$ are $r$-cross $t$-intersecting. 

Two collections of $r$ subsets $\CF_1, \ldots, \CF_r \subseteq \FS_n$ and $\CG_1, \ldots, \CG_r \subseteq\FS_n$ are called \emph{isomorphic} if there exist two elements $a, b \in \FS_n$ such that $\CF_i = a\CG_ib$ for $1 \ls i \ls r$ or $\CF_i = a\CG_i^{-1}b$ for $1 \ls i \ls r$, this relation is denoted by $(\CF_1, \ldots, \CF_r) \cong (\CG_1, \ldots, \CG_r)$. Note that if $(\CF_1, \ldots, \CF_r) \cong (\CG_1, \ldots, \CG_r)$, then $\CF_1, \ldots, \CF_r \subseteq \FS_n$ are $r$-cross $t$-intersecting if and only if $\CG_1, \ldots, \CG_r \subseteq \FS_n$ are $r$-cross $t$-intersecting.
\end{definition}

This condition differs from classical pointwise intersection, even for representations closely related to the natural action on $[n]$. To see the distinction, let $c(x)$ denote the number of cycles of $x \in \FS_n$, including $1$-cycles; for $H \ls \FS_n$, let $\orb(H)$ denote the number of orbits with respect to $H \curvearrowright [n]$. Note that $c(x) = \orb(\jk{x})$. In the natural permutation module $\BC^n$, a vector is fixed by $x$ exactly when its coordinates are constant on each cycle, so the fixed-space dimension is $c(x)$, rather than the number of fixed points of $x$. The coordinate-sum condition imposes one independent linear relation on the cycle constraints. Consequently, $\dim_{\BC}\{v \in \CS^{(n - 1, 1)}: xv = yv\} = c(x^{-1}y) - 1$. In general,  $\dim_{\BC}\{v \in \CS^{(n - 1, 1)}: g_1v = \cdots = g_rv\} = \orb\pt{\jk{g_1^{-1}g_2, \ldots, g_1^{-1}g_r}} - 1$. Thus, already for the complex standard representation, our intersection condition concerns the full cycle structure of a relative permutation. The classical bound $(n - t)!$ cannot simply be transferred to this setting.

\subsection{Our results}

If $m < n$, we regard $\FS_m = \{g \in \FS_n: g(i) = i \;\;\forall 1 \ls i \ls n - m\}$. Define four subsets of odd permutations $\FO_{n, t}^{(j)} \subseteq \FS_n \setminus \FA_n$ by
\[\FO_{n, t}^{(j)} := \left\{\begin{aligned}
	&\cb{g: g(i) = i\;\;\forall1 \ls i \ls t},&\quad&\text{if } j = 1 \text{ and } t \gs 1;\\
	&\cb{g: g(i) = i\;\;\forall1 \ls i \ls t - 1 \text{ and } g(t) = t + 1},&\quad&\text{if } j = 2 \text{ and } t \gs 1;\\
	&\cb{g: g(i) = i\;\;\forall1 \ls i \ls t - 1 \text{ and } g(t + 1) = t + 1},&\quad&\text{if } j = 3 \text{ and } t \gs 1;\\
	&\cb{g: g(i) = i\;\;\forall 1 \ls i \ls t - 2 \text{ and } g \text{ swaps } t - 1, t},&\quad&\text{if } j = 4 \text{ and } t \gs 2.
\end{aligned}\right.\]

Our main results in this paper are as follows.

\begin{theorem}\label{main_theorem_1}
	
Let $n \gg t \gs 1$ and $\CF \subseteq \FS_n$ be $r$-wise $t$-intersecting. Then
\[\abs{\CF} \ls G^*(n, t, r) := \left\{\begin{aligned}
	&(n - t + 1)!/2,&\quad&\text{if } r = 2 \text{ and } 2 \nmid n - t;\\
	&(n - t)!,&\quad&\text{if } r = 2 \text{ and } 2 \mid n - t;\\
	&(n - t)!,&\quad&\text{if } r \gs 3.
\end{aligned}\right.\]
Equality holds if and only if
\[\CF \cong \left\{\begin{aligned}
	&\FA_{n - t + 1},&\quad&\text{if } r = 2 \text{ and } 2 \nmid n - t;\\
	&\FA_{n - t} \cup \FO_{n, t}^{(j)} \text{ where } j \in \cb{1, 2, 3, 4},&\quad&\text{if } r = 2 \text{ and } 2 \mid n - t;\\
	&\FS_{n - t},&\quad&\text{if } r \gs 3.
\end{aligned}\right.\]
	
\end{theorem}

\begin{theorem}\label{main_theorem_2}
	
Let $n \gg t \gs 1$ and $\CF_1, \ldots, \CF_r \subseteq \FS_n$ be $r$-cross $t$-intersecting. Then
\[\pt{\abs{\CF_1}\cdots\abs{\CF_r}}^{1/r} \ls G(n, t, r) := \left\{\begin{aligned}
	&(n - t + 1)!/2,&\quad&\text{if } r = 2 \text{ and } 2 \nmid n - t;\\
	&(n - t + 1)!/2,&\quad&\text{if } r = 2 \text{ and } 2 \mid n - t;\\
	&(n - t)!,&\quad&\text{if } r \gs 3.
\end{aligned}\right.\]
Equality holds if and only if
\[(\CF_1, \ldots, \CF_r) \cong \left\{\begin{aligned}
	&(\FA_{n - t + 1}, \FA_{n - t + 1}),&\quad&\text{if } r = 2 \text{ and } 2 \nmid n - t;\\
	&(\FA_{n - t + 1}, \FS_{n - t + 1}\setminus\FA_{n - t + 1}),&\quad&\text{if } r = 2 \text{ and } 2 \mid n - t;\\
	&(\FS_{n - t}, \ldots, \FS_{n - t}),&\quad&\text{if } r \gs 3.
\end{aligned}\right.\]	
	
\end{theorem}

\subsection{Structure of the paper}

In Section \ref{Reduction} we reduce Theorem \ref{main_theorem_1} and \ref{main_theorem_2} in general to Theorem \ref{main_theorem_2} at $r = 2$. In Section \ref{Background} we provide the background that we will use from general representation theory, representation theory of $\FS_n$, Boolean functions and spectral graph theory. In Section \ref{Proof} we prove our main result.

\newpage
\section{Reduction}\label{Reduction}

Unless otherwise specified, $\CF_1, \ldots, \CF_r \subseteq \FS_n$ are $r$-cross $t$-intersecting means $\CF_1, \ldots, \CF_r \subseteq \FS_n$ are $r$-cross $t$-intersecting with respect to $\FS_n\curvearrowright\CS^{(n - 1, 1)}$.

\begin{lemma}
	
If Theorem \ref{main_theorem_1} holds at $r = 2$, then it also holds at $r \gs 3$.	
	
\end{lemma}

\begin{proof}
	
Let $\CF \subseteq \FS_n$ be $r$-wise $t$-intersecting with $r \gs 3$ and $\abs{\CF} \gs (n - t)! > (n - t)!/2 \gs G^*(n, t + 1, 2)$. Repeating entries shows that $\CF$ is both $2$-wise and $3$-wise $t$-intersecting. Since $\abs{\CF} > G^*(n, t + 1, 2)$, there exist $x, y \in \CF$ such that $c(x^{-1}y) = t + 1$. Write their vertex sets of cycles of $x^{-1}y$ as $C_1, \ldots, C_{t + 1}$.

For every $g \in \CF$, the $3$-wise $t$-intersecting condition says that $\orb\pt{\jk{x^{-1}y, x^{-1}g}}$ $ \gs t + 1$. Each of its orbits is a union of the cycles of $x^{-1}y$, so its orbits are exactly $C_1, \ldots, C_{t + 1}$. Thus $x^{-1}g$ preserves each $C_i$, and $\CF \subseteq x(\FS(C_1)\times\cdots\times\FS(C_{t + 1}))$. It follows that $\abs{\CF} \ls \prod_{i = 1}^{t + 1}\abs{C_i}! \ls (n - t)!$. The last inequality is strict if two blocks have sizes at least $2$. Hence equality requires $t$ singleton blocks and one block of size $n - t$. The containment is then an equality by cardinality, so $\CF$ is a $t$-coset.	
\end{proof}

\begin{lemma}
	
If Theorem \ref{main_theorem_2} holds at $r = 2$, then it also holds at $r \gs 3$.	
	
\end{lemma}

\begin{proof}
	
Write $M = (n - t)!$. If $x, y$ come from two families in a $3$-cross $t$-intersecting triple, then $c(x^{-1}y) \gs t + 1$. If $c(x^{-1}y) = t + 1$, then every $z$ from the third family satisfies
\begin{equation}\label{preserves}
x^{-1}z \text{ preserves each cycle of } x^{-1}y \text{ setwise.}
\end{equation}
Let $\CA, \CB, \CC \subseteq \FS_n$ be $3$-cross $t$-intersecting with $\abs{\CA}\cdot\abs{\CB}\cdot\abs{\CC} \gs M^3$.

First, we claim each family has size bounded above and below by constant multiples of $M$. For any two families, say $\CA, \CB$, we have $\sqrt{\abs{\CA}\cdot\abs{\CB}} \gs \sqrt{M^3/n!} > (n - 2t)!/2 = G(n, 2t + 1, 2)$ for large $n$. Thus some $x \in \CA$, $y \in \CB$ have $c(x^{-1}y) \ls 2t + 1$. For every $z \in \CC$, the orbits of $\jk{x^{-1}y, x^{-1}z}$ coarsen those cycles and can be merged into exactly $t + 1$ blocks. Hence $\CC$ is covered by at most $L$ cosets of block stabilizers, where $L$ is the number of partitions of a $(2t + 1)$-set. Each such stabilizer has order at most $M$. By symmetry every family has size at most $LM$, and the product assumption gives size at least $M/L^2$ for each.

Next, we claim the two largest families have large portions in one common $t$-coset. Order the families so that $\abs{\CA} \ls \abs{\CB} \ls \abs{\CC}$. Then $\abs{\CB} \cdot \abs{\CC} \gs M^2$, whereas $G(n, t + 1, 2) = (1/2)M$. Thus some $y \in \CB$, $z \in \CC$ have $c(y^{-1}z) = t + 1$. By (\ref{preserves}), $\CA$ lies in a coset of the stabilizer of this cycle partition. If the partition has at least two non-singleton blocks, this stabilizer has order at most $2(n - t - 1)!$, this is less than $M/L^2$ for large $n$. So the partition has $t$ singletons, and $\CA$ lies in the $t$-coset $\CU$ prescribed by the images of those singletons under $y$ and $z$. The same reasoning applies to every pair from $\CB \times \CC$ with exactly $t + 1$ relative cycles. It must produce the same $\CU$, since two distinct $t$-cosets intersect in at most $(n - t - 1)!$ permutations and both would contain $\CA$. Consequently, every such pair lies in $\CU \times \CU$. Applying $G(n, t + 1, 2) = (1/2)M$ gives $\abs{\CB\setminus\CU}\cdot\abs{\CC} \ls (1/4)M^2$  and $\abs{\CC\setminus\CU}\cdot\abs{\CB} \ls (1/4)M^2$. Since $\abs{\CB}\cdot\abs{\CC} \gs M^2$, we have $\abs{\CB\cap\CU} \gs (3/4)\abs{\CB}$ and $\abs{\CC\cap\CU} \gs (3/4)\abs{\CC}$. As $\abs{\CU} = M$, both $\abs{\CB}, \abs{\CC} \ls (4/3)M$. The product bound now gives $\abs{\CA}, \abs{\CB}, \abs{\CC} \gs (9/16)M > (1/2)M$.

Next, we claim $\CA, \CB, \CC \subseteq \CU$. Normalize $\CU = \FS_{n - t}$. Since $G(n - t, 1, 2) = (1/2)M$, between any two of these families there is a pair whose relative permutation is one cycle on the remaining $n - t$ points. Its full cycle partition consists of that cycle and the $t$ prescribed singletons. By (\ref{preserves}), every member of the third family must belong to $\CU$. Applying this to each choice of third family gives $\CA, \CB, \CC \subseteq \CU$. Their product is at least $M^3$, so $\CA = \CB = \CC = \CU$.
	
Finally, note that every triple in a non-empty $r$-cross $t$-intersecting $r$-tuple is a $3$-cross $t$-intersecting triple. Multiplying the triple bounds yields $\pt{\prod_{i = 1}^{r}\abs{\CF_i}}^{\binom{r - 1}{2}} \ls M^{3\binom{r}{3}}$, so the geometric mean is at most $M$. Equality forces equality in every triple, hence all $\CF_i$ are the same $t$-coset.	
\end{proof}

\begin{lemma}
	
If Theorem \ref{main_theorem_2} holds at $r = 2$, then Theorem \ref{main_theorem_1} also holds at $r = 2$.	
	
\end{lemma}

\begin{proof}
	
For $2 \nmid n - t$, apply Theorem \ref{main_theorem_2} to $(\CF, \CF)$. Its bound is $(n - t + 1)!/2$, and its equality classification is $(\FA_{n - t + 1}, \FA_{n - t + 1})$ up to isomorphism. This gives both the bound and its attainment.

For $2 \mid n - t$, split $\CF = \CF^+ \uplus \CF^-$ where $\CF^+ \subseteq \FA_n$ and $\CF^- \subseteq \FS_n\setminus\FA_n$. For two permutations in the same part, the relative permutation is even, so its cycle count has the same parity as $n$, and hence as $t$. The condition $c(x^{-1}y) \gs t + 1$ therefore strengthens to $c(x^{-1}y) \gs t + 2$. Apply Theorem \ref{main_theorem_2} at $t + 1$ to each diagonal pair gives $\abs{\CF^{\pm}} \ls G(n, t + 1, 2) = (n - t)!/2$. Thus $\abs{\CF} \ls (n - t)!$. In equality, Theorem \ref{main_theorem_2} at $t + 1$ says that $\CF^+$ and $\CF^-$ are full even and odd parts of $t$-cosets defined by partial bijections. Normalize $\CF^+ = \FA_{n - t}$ and let $\CF^- = \cb{g \notin \FA_n: g(a_i) = b_i\;\;\forall 1 \ls i \ls t}$, where $A = \cb{a_1, \ldots, a_t}$, $B = \cb{b_1, \ldots, b_t}$ are $t$-subsets of $\cb{1, \ldots, n}$. Fix any $g_0 \in \CF^-$. Define
\[d := \abs{\cb{\varnothing \ne A' \subseteq A \cap \cb{1, \ldots, t}: g_0(A') = A' \text{ and } g_0|_{A'} \text{ is cyclic}}}.\]

We claim $\CF^+, \CF^- \subseteq \FS_n$ are $2$-cross $t$-intersecting if and only if $d \gs t - 1$. If $d \gs t - 1$, then for any $(x, y) \in \CF^+\times\CF^-$, one has $c(x^{-1}y) \gs d + 1 \gs t$ and $x^{-1}y \notin \FA_n$ raises that to $c(x^{-1}y) \gs t + 1$, i.e., $\CF^+, \CF^- \subseteq \FS_n$ are $2$-cross $t$-intersecting. If $d \ls t - 2$, we need to find $(x_0, y_0) \in \CF^+ \times \CF^-$ such that $c(x_0^{-1}y_0) \ls t$. Write $A\setminus\cb{1, \ldots, t} = \cb{\alpha_1, \ldots, \alpha_s}$. Pick any $\beta_1, \ldots, \beta_{s + 2} \notin \cb{1, \ldots, t} \cup A \cup B$. Set
\[x_0 := \left\{\begin{aligned}
	&(\alpha_1\;\;\beta_1)\cdots(\alpha_s\;\;\beta_s),&\quad&\text{if } 2 \mid s;\\
	&(\alpha_1\;\;\beta_1)\cdots(\alpha_s\;\;\beta_s)(\beta_{s + 1}\;\;\beta_{s + 2}),&\quad&\text{if } 2 \nmid s.
\end{aligned}\right.\]
Note that $x_0 \in \CF^+$. The prescribed arrows for $x_0^{-1}y_0$ are $a_i\mapsto x_0^{-1}(b_i)$. No arrow enters any $\alpha_j$, since $x_0(\alpha_j) \notin B$. Thus the only already closed cycles are the $d$ cycles formed by the prescribed arrows entirely inside $\cb{1, \ldots, t}$. Join the remaining paths into one or two cycles. The total are $d + 1$ or $d + 2$. Choose the odd $x_0^{-1}y_0$ so that $y_0 \in \CF^-$ and $c(x_0^{-1}y_0) \ls d + 2 \ls t$, i.e., $\CF^+, \CF^- \subseteq \FS_n$ are not $2$-cross $t$-intersecting.

In order that $d \gs t - 1$, one must have $\CF^- \cong \FO_{n, t}^{(j)}$ for some $j \in \cb{1, 2, 3, 4}$.	
\end{proof}

\begin{lemma}
	
Let $\CG \subseteq \FS_n$ with $\abs{\CG} = (n - k)!/2$ such that $c(xy^{-1}) \gs k + 2$ for any $(x, y) \in \FA_{n - k} \times \CG$. Then $\CG = \FA_{n - k}$ if $2 \mid n - k$ and $\CG = \FS_{n - k} \setminus \FA_{n - k}$ if $2 \nmid n - k$.	
	
\end{lemma}

\begin{proof}
	
Fix $y \in \CG$ and delete the first $k$ letters from the cycles of $xy^{-1}$. To see how deletion works, take $n = 6$, $k = 3$, with $y^{-1} = (4\;1\;5)(6)(2\;3)$ and $x = (4\;5\;6)$. Crossing out $1, 2, 3$ in the cycles of $y^{-1}$ gives $(4\;5)(6)$, and multiplying on the left by $x$ gives $(4\;6)(5)$. Multiplying first gives $xy^{-1} = (4\;1\;6)(5)(2\;3)$, and crossing out $1, 2, 3$ again gives $(4\;6)(5)$. In general, when we follow a cycle of $y^{-1}$ from one retained element to the next, $x$ fixes all the deleted elements along the way and acts only on the next retained element. This is why deletion and left multiplication by $x$ give the same result in either order. 

Thus, for fixed $y$, the results after deletion come from multiplying one fixed permutation on the left by all even permutations $x$. These products have the same parity, and distinct choices of $x$ give distinct products, so the results are exactly all even permutations or all odd permutations of the last $n - k$ elements. Each class has a permutation with at most two cycles. 

Now suppose $y$ moves one of the first $k$ elements. Then $xy^{-1}$ moves it too, since $x$ fixes it. At most $k - 1$ cycles can lie entirely among the first $k$ elements, because $k$ such cycles would require every one of those elements to be a fixed point. Every other cycle leaves exactly one cycle after deletion. Choosing $x$ so that at most two cycles remain after deletion gives $c(xy^{-1}) \ls (k - 1) + 2 = k + 1$, a contradiction. Hence $y$ fixes the first $k$ elements, which contribute exactly $k$ cycles. 

The last $n - k$ elements must always contribute at least two cycles, so their parity class must exclude the full cycle, whose sign is $(-1)^{n - k - 1}$. Since $x$ is even and taking inverses preserves parity, $y$ must have sign $(-1)^{n - k}$. The given size of $\CG$ fills that entire class.
\end{proof}

\section{Background}\label{Background}

\subsection{General representation theory}

Let $G$ be a finite group. A \emph{complex representation} of $G$ is a pair $(\rho, V)$, where $V$ is a finite-dimensional complex vector space and $\rho: G \rightarrow \GL(V)$ is a homomorphism. An \emph{equivalence} between two representations $(\rho, V)$ and $(\rho', V')$ is a linear isomorphism $f: V \rightarrow V'$ such that $f(\rho(g)(v)) = \rho'(g)(f(v))$ for all $g \in G$ and $v \in V$. The representation $(\rho, V)$ is said to be \emph{irreducible} if there is no non-zero proper subspace of $V$ which is $\rho(g)$-invariant for all $g \in G$. There are only finitely many equivalence classes of irreducible complex representations of $G$. The \emph{character} $\theta_\rho$ of $\rho$ is the map defined by $\theta_\rho(g) = \mathrm{Tr}(\rho(g))$. We denote by $\CR(G)$ the set of all complex irreducible characters of $G$.

\subsection{Representation theory of $\FS_n$}

Our treatment follows Sagan \cite{MR1824028}. A partition of $n$, written $\lambda\vdash n$, is a non-increasing sequence of positive integers $\lambda = (\lambda_1, \ldots, \lambda_r)$ whose sum is $n$. Repeated parts may be abbreviated, as in $(3^1, 2^2) = (3, 2, 2)$. 
The lexicographic order compares the first unequal parts, we say that $\lambda > \mu$ if $\lambda_j > \mu_j$ where $j = \min\{i \in [n]: \lambda_i \ne \mu_i\}$. 
The cycle type of a permutation is the partition formed by its disjoint cycle lengths, including fixed points as cycles of length one. Two permutations in $\FS_n$ are conjugate exactly when they have the same cycle type.

The Young diagram of $\lambda$ has left-aligned rows, with $\lambda_i$ boxes in row $i$. Filling the boxes with $1, \ldots, n$, each used once, gives a tableau $\tau$ of shape $\lambda$. Its tabloid $[\tau]$ records the set of entries in each row. If $R_i$ and $C_j$ are the sets of entries in row $i$ and column $j$, respectively, the row and column stabilizers are $R_\tau = \prod_{i}\FS(R_i)$ and $C_\tau = \prod_{j}\FS(C_j)$. The $\lambda$-tabloids form a basis of the complex permutation module $\CM^\lambda$, with $\FS_n$ acting by permuting the entries. For each tableau $\tau$ the associated polytabloid is $e_\tau = \sum_{\pi\in C_\tau}\sgn(\pi)\pi[\tau]$. The polytabloids of shape $\lambda$ span the Specht module $\CS^\lambda$. The Specht modules, one for each $\lambda\vdash n$, give all complex irreducible representations of $\FS_n$ up to isomorphism, each exactly once. Write $\chi^\lambda$ for the character of $\CS^\lambda$ and $\xi^\lambda$ for the character of $\CM^\lambda$. Then $\xi^\lambda(\sigma)$ counts the $\lambda$-tabloids fixed by $\sigma$. The modules $\CS^{(n)}$, $\CS^{(n - 1, 1)}$, and $\CS^{(1^n)}$ are the trivial, standard, and sign representations, respectively.

A generalized tableau has content $\mu$ if the entry $i$ occurs $\mu_i$ times. It is semistandard if its entries are weakly increasing along rows and strictly increasing down columns. The Kostka number $K_{\lambda, \mu}$ counts semistandard tableaux of shape $\lambda$ and content $\mu$. Young's rule tells us $\xi^\mu = \chi^\mu +  \sum_{\lambda>\mu}K_{\lambda, \mu}\cdot\chi^\lambda$.

The transpose partition $\lambda^\mathsf{T}$ has row lengths equal to the column lengths of $\lambda$. Note that $\lambda_1 = c(\lambda^\sfT)$ if $\lambda = (\lambda_1, \ldots, \lambda_r) \vdash n$. We have $\CS^{\lambda^\mathsf{T}} = \CS^\lambda\otimes\sgn$.

Let $p = p(n)$ be the partition function of $n$. Let $\nu_1, \ldots, \nu_p \vdash n$ be all the partitions with $(n) = \nu_1 > \cdots > \nu_p = (1^n)$ in lexicographic order. Let $q = q(k)$ such that $\nu_q = (n - k, 1^k) \vdash n$. Let $\chi^i := \chi^{\nu_i}$ and $\xi^i := \xi^{\nu_i}$. Let $D := \mathrm{diag}\cb{\chi^1(1), \ldots, \chi^p(1)}$. Let $C$ be the character table of $\FS_n$ with rows and columns indexed by irreducible characters / conjugacy classes in decreasing lexicographic order (so the $(i, j)$-entry of $C$ is $\chi^i(\nu_j)$). Let $\widetilde{C} = (\chi^i(\nu_j))_{1 \ls i, j \ls q}$. We identify a subset $A \subseteq \FS_n$ with its characteristic function $1_A: \FS_n \rightarrow \cb{0, 1} \subseteq \BR$. Let $V_k := \{\sum_{A \subseteq \FS_n} c_A \cdot 1_A: c_A \in \BR \text{ and } A \text{ is a } k\text{-coset}\}$ and $\sgn\cdot V_k := \{\sgn\cdot f: f \in V_k\}$ and $W_k := V_k \oplus \sgn\cdot V_k$. We borrow three lemmas from \cite{MR2784326}.

\begin{lemma}\label{Lemma2_in_EFP}
	
(\cite[Lemma 2]{MR2784326}) $\chi^\lambda(1) = \Omega_k(n^{k + 1})$ for any $\lambda\vdash n$ with $c(\lambda), c(\lambda^\sfT) < n - k$.
	
\end{lemma}

\begin{lemma}\label{Lemma5_in_EFP}
	
(\cite[Lemma 5]{MR2784326}) $\abs{\cb{g\in\FS_n: g \sim \lambda}} = \Omega_s((n - 1)!)$ for any $\lambda\vdash n$ with $c(\lambda^\sfT) \gs n - s$ where $n > 2s$.
	
\end{lemma}

\begin{lemma}\label{Lemma7_in_EFP}
	
(\cite[Lemma 7]{MR2784326}) Let $\lambda\vdash n$ with $c(\lambda^\sfT) \gs n - 2k - 1$. Let $w = 1_\lambda$. If $\rho\vdash n$ with $\chi^\rho(1) = \Omega_k(n^{k + 1})$, then $\abs{E_w(\chi^\rho)} = (n - 1)! \cdot ((n)_k - 1)^{-1} \cdot O_k(n^{-1/2})$.	
	
\end{lemma}

Combining Lemma \ref{Lemma2_in_EFP}, \ref{Lemma5_in_EFP} and \ref{Lemma7_in_EFP}, one has the following.

\begin{lemma}\label{Lemma257}
	
Let $n \gg k$. If $c(\nu_i), c(\nu_i^\sfT) < n - k$ and $c(\nu_j^\sfT) \gs n - 2k - 1$, then $\abs{(D^{-1}C)_{i, j}} = ((n)_k - 1)^{-1} \cdot O_k(n^{-1/2})$.	
	
\end{lemma}

\begin{definition}
	
Assume $n > 3k + 1$, and let $\mu = (\mu_1, \ldots, \mu_r) \vdash n$ with $\mu_1 \gs n - k$. We define $\Spl(\mu) := (\mu_1 - k - 1, k + 1, \mu_2, \ldots, \mu_r) \vdash n$.	
	
\end{definition}

\begin{theorem}\label{minor}
	
(\cite[Theorem 20 and 21]{MR2784326})  If $n > 3k + 1$, then $\det\widetilde{C}\ne0$ and independent of $n$. Moreover, if each $\mu_j \in \cb{\nu_j, \Spl(\nu_j)}$ then $(\chi^i(\mu_j))_{1 \ls i, j \ls q} = \widetilde{C}$.
	
\end{theorem}

\subsection{Boolean functions}

Let $\mathbf{P}_k: \BR^{\FS_n} \rightarrow V_k$ be the orthogonal projection. For $f \in \BR^{\FS_n}$, let $\norm{f} := \sqrt{\sum_{x \in \FS_n}f(x)^2/n!}$.

\begin{lemma}\label{proj_norm}
	
(\cite[Lemma 11]{MR3708207}) Let $\CF \subseteq \FS_n$. Then $\norm{\mathbf{P}_k1_\CF} = O_k(n^{k/2})\cdot\abs{\CF}/n!$.	
	
\end{lemma}

\begin{theorem}\label{symmetric_difference}
	
(\cite[Theorem 3]{MR3708207}) Let $\CF \subseteq \FS_n$ with $1_\CF \subseteq V_k$ and $\abs{\CF} = \alpha\cdot\pt{n - k}!$ where $\alpha$ is a constant independent of $n$. Then there is a union $\CG$ of $\fl{\alpha + 1/2}$ $k$-cosets such that $\abs{\CF \triangle \CG} = O_k(n^{-1/2})\cdot\abs{\CF} \cdot \alpha$.	
	
\end{theorem}

\subsection{Spectral graph theory}

For any square matrix $A$, we denote by $\spec(A)$ the set of all eigenvalues of $A$. A real function $w$ on a (finite) group $\Gamma$ is \emph{symmetric} if $w(g^{-1}) = w(g)$ for any $g \in \Gamma$. A real function $w$ on $\Gamma$ can be regarded as a real square matrix $A_w$ whose rows and columns are indexed by elements of $\Gamma$ and the $(x, y)$-entry of this matrix is $w(xy^{-1})$.

\begin{theorem}\label{Babai}
	
(\cite[Theorem 10]{MR2784326}) Let $w$ be a real symmetric class function on a group $\Gamma$. Then $\spec(A_w) = \cb{E_w(\theta) := \theta(1)^{-1}\cdot\sum_{g \in G}\theta(g)w(g): \theta \in \CR(\Gamma)}$, and the eigenvalue $\lambda$ has multiplicity $\sum_{\theta \in \CR(\Gamma): E_w(\theta) = \lambda}\theta(1)^2$.
\end{theorem}

Let $\Gamma = (V, E)$ be a (finite simple undirected) graph. A real function $w$ on $\binom{V}{2}$ is \emph{adjacent} if $\supp(w) \subseteq E$. Weights may have either sign; adjacency means only that weights vanishes on non-edges. A real function $w$ on $\binom{V}{2}$ can be regarded as a real symmetric zero-diagonal square matrix $A_w$ whose rows and columns are indexed by $V$ and the $(i, j)$-entry of this matrix is $w(\cb{i, j})$. Let $u$ be the all-one column vector. $w$ is \emph{$d$-regular} if $A_w \cdot u = d \cdot u$.

\begin{theorem}\label{Hoffman}
	
(\cite[Theorem 13]{MR4218548}) Let $\Gamma = (V, E)$ be a graph and $w$ be a real adjacent $(d - 1)$-regular function on $\binom{V}{2}$ with $d > 1$. Suppose $A_w$ has spectral radius $1$ on $u^\perp$. If no edges joins $A$ to $B$ where $A, B \subseteq V$, then $\sqrt{\abs{A} \cdot \abs{B}} \ls \abs{V}/d$. If equality holds, then $\abs{A} = \abs{B}$ and $1_A, 1_B \in \BR u + \ker(A_w^2 - \id)$.
	
\end{theorem}

\section{Proof of Theorem \ref{main_theorem_2} at $r = 2$}\label{Proof}

\begin{proposition}
	
Let $n \gg k \gs 0$. Let $\CF, \CG \subseteq \FS_n$ such that $c(xy^{-1}) \gs k + 2$ for any $(x, y) \in \CF \times \CG$. Then $\sqrt{\abs{\CF}\cdot\abs{\CG}} \ls (n - k)!/2$. Moreover, if $\sqrt{\abs{\CF}\cdot\abs{\CG}} = (n - k)!/2$, then $\abs{\CF} = (n - k)!/2$ and $1_\CF \in W_k$.
	
\end{proposition}

\begin{proof}
	
Let $N = (n)_k := n!/(n - k)!$. It suffices to show there exists $x \in \BR^p$ such that $\supp(x) \subseteq \cb{i: c(\nu_i) \ls k + 1}$ and $(D^{-1} Cx)_1 = 2N - 1$ and $\abs{(D^{-1} Cx)_i} \ls 1$ for any $2 \ls i \ls p$. For $k = 0$, simply take $x = (1, 0, \ldots, 0)^\sfT \in \BR^p$. A character value has absolute value at most its degree, so this works. Assume below that $n \gg k \gs 1$ and hence $N \gs 2$. Define 
\[u := \widetilde{C}^{-1}(N, 0, \ldots, 0)^{\mathsf{T}} \text{ and } v := \widetilde{C}^{-1}(N - 1, -\chi^2(1), \ldots, -\chi^q(1))^{\mathsf{T}} \in \BR^q.\]
Note that $\abs{u_j}, \abs{v_j} = O_k(N)$ for any $1 \ls j \ls q$ since $\widetilde{C}^{-1}$ depends only on $k$ by Theorem \ref{minor} and $\chi^j(1) \ls N$ for any $2 \ls j \ls q$.

First, we claim $v_q = 0$. By Young's rule, we have $\xi^q = \chi^1 + \sum_{i = 2}^{q}m_i\chi^i$ and $\xi^q(1) = N$ and $\xi^q(\nu_j) = 0$ for any $2 \ls j \ls q$. Thus
\[k! \cdot v_q = \sum_{j = 1}^{q}\xi^q(\nu_j) \cdot v_j = (N - 1) - \sum_{i = 2}^{q}m_i \cdot \chi^i(1) = 0.\]

Now put $\varepsilon := \sgn((n - k, 1^k))$ and $A := \{1 \ls i \ls q - 1: \sgn(\nu_i) = \varepsilon\}$ and $B := \cb{1, \ldots, q - 1}\setminus A$. Now we choose $x \in \BR^p$ such that $\supp(x) \subseteq \cb{1, \ldots, q} \cup \{\sigma(1), \ldots, \sigma(q - 1)\}$, and for $i \in \supp(x)$, set
\[x_i = \left\{\begin{aligned}
	&u_i,&\quad&\text{if } i \in A \cup \cb{q};\\
	&v_i,&\quad&\text{if } i \in B;\\
	&v_{\sigma^{-1}(i)},&\quad&\text{if } i \in \sigma(A);\\
	&u_{\sigma^{-1}(i)},&\quad&\text{if } i \in \sigma(B).
\end{aligned}\right.\]
We check the number of parts for each type in this set. For $i < q$, the first part of $\nu_i$ is at least $n - k$, since $\nu_i$ comes before $(n - k, 1^k)$ in decreasing lexicographic order. The remaining parts therefore sum to at most $k$. If there were $k$ remaining parts, they would all be $1$, forcing $\nu_i = \nu_q$. Thus $c(\nu_i) \ls k$. Splitting replaces one part by two, so $c(\nu_{\sigma(i)}) = c(\nu_i) + 1 \ls k + 1$ for $1 \ls i \ls q - 1$. Finally, $\nu_q$ itself has $k + 1$ parts. Hence every index $i$ in $\supp(x)$ satisfies $c(\nu_i) \ls k + 1$.

Substituting the piecewise formula for $x$ gives, for every $i$,
\[\begin{aligned}
(Cx)_i
&= \sum_{j \in A\cup\cb{q}}C_{i, j}\cdot u_j + \sum_{j \in B}C_{i, j}\cdot v_j + \sum_{j \in \sigma(A)}C_{i, j}\cdot v_{\sigma^{-1}(j)} + \sum_{j \in \sigma(B)}C_{i, j}\cdot u_{\sigma^{-1}(j)}\\
&= \sum_{j \in A\cup\cb{q}}C_{i, j}\cdot u_j + \sum_{j \in B}C_{i, j}\cdot v_j + \sum_{j \in A}C_{i, \sigma(j)}\cdot v_{j} + \sum_{j \in B}C_{i, \sigma(j)}\cdot u_{j}\\
&= \sum_{j \in A\cup\cb{q}}(C_{i, j}\cdot u_j + C_{i, \sigma(j)}\cdot v_{j}) + \sum_{j \in B}(C_{i, j}\cdot v_j + C_{i, \sigma(j)}\cdot u_{j})\\
\end{aligned}\]

\textbf{Case 1:} $1 \ls i \ls q$. On these rows, Theorem \ref{minor} gives $C_{i, \sigma(j)} = C_{i, j}$. Also, $v_q = 0$. Thus
\[(D^{-1}Cx)_i = \chi^i(1)^{-1}\cdot\sum_{j = 1}^{q}\widetilde{C}_{i, j}(u_j + v_j) = \left\{\begin{aligned}
	&2N - 1,&\quad&\text{if } i = 1;\\
	&-1,&\quad&\text{if } 2 \ls i \ls q.
\end{aligned}\right.\]

\textbf{Case 2:} $i > q$ and $c(\nu_i) \gs n - k$. The first column of $\nu_i$ has length $c(\nu_i)$, so its transpose is some $\nu_r$ with $r \ls q$. The character degree stays the same under transposition, and each character value is multiplied by the sign of its column type. Each $u_j$ is on a column of sign $\varepsilon$, and every $v_j$ is on a column of sign $-\varepsilon$. Therefore
\[(D^{-1}Cx)_i = \varepsilon\cdot\frac{(\widetilde{C}u)_r - (\widetilde{C}v)_r}{\chi^r(1)} = \left\{\begin{aligned}
	&\varepsilon\pt{N - (N - 1)} = \varepsilon,&\quad&\text{if } r = 1;\\
	&\varepsilon\cdot\frac{0 - (-\chi^r(1))}{\chi^r(1)} = \varepsilon,&\quad&\text{if } 2 \ls r \ls q.
\end{aligned}\right.\]
So every row in this range has value exactly $\varepsilon$.

\textbf{Case 3:} $i > q$ and $c(\nu_i) < n - k$. Here both the first row and the first column of $\nu_i$ are shorter than $n - k$. Lemma \ref{Lemma257} gives
\[\abs{(D^{-1} Cx)_i}
\ls \sum_{j \in \supp(x)}\abs{(D^{-1}C)_{i, j}}\cdot\abs{x_j}
= \frac{N\cdot O_k(n^{-1/2})}{N - 1} \rightarrow 0.\qedhere\]
\end{proof}

\begin{proposition}
	
Let $n \gg k \gs 0$. Let $\CF \subseteq \FS_n$ such that $\abs{\CF} = (n - k)!/2$ and $1_\CF \in W_k$. Then $\CF \cong \FA_{n - k}$.
	
\end{proposition}

\begin{proof}
	
For $k = 0$, this follows immediately because every function in $W_0$ is constant on each parity class. Assume $k \gs 1$.

Write $1_\CF = f + \sgn\cdot g$ with $f, g \in V_k$. On even permutations $1_\CF = f + g$, and on odd permutations $1_\CF = f - g$. In fact, both $f + g$ and $f - g$ take values in $\cb{0, 1}$ on all of $\FS_n$. To see this, a product of at most four $k$-coset indicators is either zero or the indicator of a set obtained by prescribing at most $4k$ images. Such a set has equally many even and odd permutations. Now let $u = f + g$. The non-negative function $u^2(u - 1)^2$ is a linear combination of these products, so its sum over the even permutations equals its sum over the odd permutations. Every term in the even sum is zero because $u = 1_\CF$ there. Thus the odd sum is also zero, and $u$ is Boolean everywhere. The same argument, starting on the odd permutations, works for $f - g$.

Each $k$-coset itself is balanced between the two parities, so the sums of any function in $V_k$ over the two parities are equal. Consequently, the sets with indicators $f + g$ (resp. $f - g$), namely, $\{x \in \FS_n: (f + g)(x) = 1\}$ (resp. $\{x \in \FS_n: (f - g)(x) = 1\}$) have sizes twice the even (resp. odd) parts of $\CF$. Their sizes therefore add up to $(n - k)!$.

For arbitrarily $\CG \subseteq \FS_n$ with $1_\CG \in V_k$ and $\abs{\CG} = \alpha\cdot(n - k)!$, Theorem \ref{symmetric_difference} gives a union of $\fl{\alpha + 1/2}$ $k$-cosets whose symmetric difference with $\CG$ has size $\abs{\CG}\cdot O_k(n^{-1/2})$. If $0 < \alpha \ls 1/2$, the union is either empty or one whole $k$-coset. Its symmetric difference with $\CG$ has size at least $\abs{\CG}$ in either case. This contradicts Theorem \ref{symmetric_difference} for sufficiently large $n$. Thus $\cb{x \in \FS_n: (f + g)(x) = 1}$ and $\cb{x \in \FS_n: (f - g)(x) = 1}$ cannot both be non-empty, since the smaller would have size at most $(n - k)!/2$. Without loss of generality, we may assume that $\CG := \{x \in \FS_n: (f + g)(x) = 1\} \ne \varnothing$ and $\{x \in \FS_n: (f - g)(x) = 1\} = \varnothing$. Then $\CF$ is one parity half of $\CG$ and $\abs{\CG} = (n - k)!$. Applying Theorem \ref{symmetric_difference} with $\alpha = 1$ gives a $k$-coset $\CH$ such that $\abs{\CG \triangle \CH} = (n - k)!\cdot O_k(n^{-1/2})$. We are going to show $\CG = \CH$. Since $1_\CG, 1_\CH \in V_k$, we have $1_\CG - 1_\CH = \mathbf{P}_k1_{\CG\setminus\CH} - \mathbf{P}_k1_{\CH\setminus\CG}$. Hence
\[\sqrt{\abs{\CG\triangle\CH}/n!} = \norm{1_\CG - 1_\CH} \ls \norm{\mathbf{P}_k1_{\CG\setminus\CH}} + \norm{\mathbf{P}_k1_{\CH\setminus\CG}} = O_k(n^{k/2})\cdot\abs{\CG\triangle\CH}/n!\]
by Lemma \ref{proj_norm}. Thus $\abs{\CG\triangle\CH} = \Omega_k(n^{-k})\cdot n!$. Combining the two inequalities, we conclude that $(n - k)!\cdot n^{-1/2} \gtrsim_k n! \cdot n^{-k}$ if $\CG \ne \CH$, a contradiction. So $\CG = \CH$ and $\CF \cong \FA_{n - k}$.\qedhere
\end{proof}


\section*{Acknowledgement}

J. Liao is supported by the National Natural Science Foundation of China (Grant
12601644). Y. Yang is supported by the National Natural Science Foundation of China (Grant
12601649). The authors acknowledge the use of ChatGPT 6.2 Sol during the exploratory stage of this project. All mathematical arguments and proofs presented in the final manuscript were developed and rigorously verified by the authors. The authors take full responsibility for the content of the manuscript.

\bibliographystyle{abbrv}

\begin{thebibliography}{99}
\bibitem{MR0546860}L. Babai, Spectra of Cayley graphs, J. Combin. Theory Ser. B {\bf 27} (1979), no.~2, 180--189; MR0546860
\bibitem{MR4421401}D.~C. Ellis, Intersection problems in extremal combinatorics: theorems, techniques and questions old and new, in {\it Surveys in combinatorics 2022}, 115--173, London Math. Soc. Lecture Note Ser., 481, Cambridge Univ. Press, Cambridge, 2022; MR4421401
\bibitem{MR3708207}D.~C. Ellis, Y. Filmus and E. Friedgut, Low-degree Boolean functions on $S_n$, with an application to isoperimetry, Forum Math. Sigma {\bf 5} (2017), Paper No. e23, 46 pp.; MR3708207
\bibitem{MR2784326}D.~C. Ellis, E. Friedgut and H. Pilpel, Intersecting families of permutations, J. Amer. Math. Soc. {\bf 24} (2011), no.~3, 649--682; MR2784326
\bibitem{MR4484211}D.~C. Ellis and N. Lifshitz, Approximation by juntas in the symmetric group, and forbidden intersection problems, Duke Math. J. {\bf 171} (2022), no.~7, 1417--1467; MR4484211
\bibitem{MR0140419}P. Erd\H os, C. Ko and R. Rado, Intersection theorems for systems of finite sets, Quart. J. Math. Oxford Ser. (2) {\bf 12} (1961), 313--320; MR0140419
\bibitem{MR0439648}P. Frankl and M.-M. Deza, On the maximum number of permutations with given maximal or minimal distance, J. Combinatorial Theory Ser. A {\bf 22} (1977), no.~3, 352--360; MR0439648
\bibitem{MR3534067}P. Frankl and N. Tokushige, Invitation to intersection problems for finite sets, J. Combin. Theory Ser. A {\bf 144} (2016), 157--211; MR3534067
\bibitem{MR4218548}W.~H. Haemers, Hoffman's ratio bound, Linear Algebra Appl. {\bf 617} (2021), 215--219; MR4218548
\bibitem{MR1824028}B.~E. Sagan, {\it The symmetric group}, second edition, 
Graduate Texts in Mathematics, 203, Springer, New York, 2001; MR1824028
\end{thebibliography}

\end{document}